\documentclass[11pt]{amsart}

\usepackage[a4paper,margin=27mm]{geometry}
\usepackage[T1]{fontenc}
\usepackage{amsmath,amssymb,amsthm,esint,indentfirst,xcolor}
\usepackage[colorlinks,citecolor=red,linkcolor=blue,urlcolor=cyan]{hyperref}

\newtheorem{theorem}{Theorem}[section]
\newtheorem{proposition}[theorem]{Proposition}
\newtheorem{lemma}[theorem]{Lemma}
\newtheorem{Definition}[theorem]{Definition}
\newtheorem{corollary}[theorem]{Corollary}
\theoremstyle{definition}
\newtheorem{remark}[theorem]{Remark}

\numberwithin{equation}{section}
\allowdisplaybreaks[1]
\DeclareMathOperator{\Vol}{Vol}%
\DeclareMathOperator{\diag}{diag}%
\DeclareMathOperator{\supp}{supp}%
\DeclareMathOperator{\tr}{Tr}%
\DeclareMathOperator{\Diam}{Diam}%

\newcommand{\eps}{\varepsilon}%
\newcommand{\BB}{\mathbb{B}}%
\newcommand{\CC}{\mathbb{C}}%
\newcommand{\DD}{\mathbb{D}}%
\newcommand{\RR}{\mathbb{R}}%
\newcommand{\calB}{\mathcal{B}}%
\newcommand{\calO}{\mathcal{O}}%
\newcommand{\pd}{\partial}
\newcommand{\mA}{\mathrm{A}}
\newcommand{\mM}{\mathrm{M}}
\newcommand{\mT}{\mathrm{T}}
\newcommand{\mU}{\mathrm{U}}
\renewcommand{\geq}{\geqslant}%
\renewcommand{\leq}{\leqslant}%

\title{Plurisubharmonicity and $L^p$ extension indices on balanced domains}

\author{Shitong Wang}
\address{School of Mathematics, Sun Yat-sen University, Guangzhou 510275, China}
\email{wangsht57@mail2.sysu.edu.cn}

\author{Wang Xu}
\address{School of Mathematics, Sun Yat-sen University, Guangzhou 510275, China}
\email{xuwang@amss.ac.cn; xuwang6@mail.sysu.edu.cn}

\begin{document}
	
	\begin{abstract}
		We study the relation between plurisubharmonicity and $L^p$ extension indices on a family of bounded balanced domains having the same shape. For a smooth real-valued function $\varphi$ on a bounded balanced domain $D$, we establish a third-order expansion of the $L^p$ extension index $L_\varphi^{(p)}(0,tD)$ as $t\to0^+$, and interpret the second-order coefficient in terms of $\sqrt{-1}\partial\bar{\partial}\varphi$ and the Bergman metric of $D$. As an application, we obtain a quantitative characterization of the positivity of $\sqrt{-1}\partial\bar{\partial}\varphi$ via $L^p$ extension indices.
	\end{abstract}
	
	

	\thanks{The second author is supported by National Key R\&D Program of China (No. 2024YFA1015200) and National Natural Science Foundation of China (No. 12501107).}
	
	\maketitle
	
	\section{Introduction}
	
	The $L^2$ extension theorem of Ohsawa--Takegoshi \cite{OT}, together with its various generalizations, has many applications in several complex variables and complex geometry. After the breakthrough of Zhu--Guan--Zhou \cite{ZGZ}, B{\l}ocki \cite{Blo13} and Guan--Zhou \cite{GZ12,GZ15} further established $L^2$ extension theorems with optimal estimates. As an application, Guan--Zhou \cite{GZ15} showed that their optimal $L^2$ extension theorem implies Berndtsson's \cite{Berndt} theorem on the plurisubharmonic variation of Bergman kernels.
	
	Motivated by the work in \cite{Dem, GZ15}, Deng, Ning, Wang, Zhang and Zhou \cite{DWZZ, DNW, DNWZ} turned their attention to the converse of $L^2$ extension theorems. They showed that an upper semi-continuous function satisfying the multiple coarse $L^2$ extension property or the optimal $L^2$ extension property must be plurisubharmonic. In this note, we will investigate further relations between plurisubharmonicity and $L^2$ extension properties.
	
	Recall that a \textit{holomorphic cylinder} in $\CC^n$ is a domain of the form
	\[ P = P_{\mU,r,s} = \mU(\DD_r\times\BB_s^{n-1}), \]
	where $r,s>0$ are constants and $\mU\in U(n)$ is a unitary matrix (see \cite{DNW}). Let $\varphi$ be an upper semi-continuous function defined on a domain $\Omega\subset\CC^n$. By the theorems of Guan--Zhou \cite{GZ15} and Deng--Ning--Wang \cite{DNW}, $\varphi$ is plurisubharmonic if and only if for any $x\in\Omega$ with $\varphi(x)>-\infty$, and any holomorphic cylinder $P$ with $x+P\Subset\Omega$, there exists a holomorphic function $f\in\calO(x+P)$ such that $f(x)=1$ and
	\begin{equation*}
		\int_{x+P} |f|^2e^{-\varphi} dV \leq \Vol(P) e^{-\varphi(x)}.
	\end{equation*}
	Such a characterization also holds with holomorphic cylinders replaced by \textit{holomorphic ellipsoids} (see Li--Xu--Zhou \cite{LXZ} for details).
	
	By definition, holomorphic cylinders (or holomorphic ellipsoids) are domains obtained by stretching and rotating the fixed model $\DD\times\BB^{n-1}$ (or $\BB^n$). These domains are \textit{balanced}: a domain $D$ in $\CC^n$ is called balanced if $\tau z\in D$ for any $z\in D$ and any $\tau\in\CC$ with $|\tau|\leq1$. It is natural to seek a more general characterization of plurisubharmonic functions with an arbitrary bounded balanced domain as the model. For convenience, we introduce a concept describing balanced domains with the same shape.
	
	\begin{Definition} \label{Def:SameShape}
		Let $B\subset\CC^n$ be a balanced domain. We say that another balanced domain $D\subset\CC^n$ has the \emph{same shape} as $B$ if there exist a diagonal matrix $\mA = \diag(a_1,\ldots,a_n)$ with $a_j>0$ and a unitary matrix $\mU\in U(n)$ such that
		\[ D = \mU\mA B := \{ \mU(\mA(z)): z\in B \}. \]
	\end{Definition}
	
	With this terminology, holomorphic ellipsoids are precisely those balanced domains with the same shape as the unit ball $\BB^n$, and holomorphic cylinders are balanced domains with the same shape as the standard cylinder $\DD\times\BB^{n-1}$ (with $\mA=\diag(r,s,\cdots,s)$).
	
	First, we extend and unify the mean-value characterizations of plurisubharmonic functions given in \cite{DNW,LXZ}.
	
	\begin{theorem} \label{Thm:MVIneq}
		Let $B\subset\CC^n$ be a bounded balanced domain and $\calB$ the family of all balanced domains with the same shape as $B$. Then an upper semi-continuous function $\varphi$ defined on a domain $\Omega\subset\CC^n$ is plurisubharmonic if and only if
		\begin{equation*}
			\varphi(x) \leq \frac{1}{\Vol(D)} \int_{x+D}\varphi(z)\,dV(z)
		\end{equation*}
		for every $x\in\Omega$ and every $D\in\calB$ such that $x+D\Subset\Omega$.
	\end{theorem}
	
	As a corollary, an upper semi-continuous function is plurisubharmonic if and only if its pullback by every invertible complex affine map is subharmonic (see Corollary \ref{Cor:Affine}).
	
	We then study the relation between plurisubharmonicity and $L^2$ extension properties on balanced domains. In the celebrated work \cite{GZ15}, Guan--Zhou proved several general optimal $L^2$ extension theorems. In particular, given a bounded \textit{pseudoconvex} balanced domain $D\subset\CC^n$ and a plurisubharmonic function $\varphi$ on $D$, if $\varphi(0)>-\infty$, then there exists an $f\in\calO(D)$ such that $f(0)=1$ and
	\begin{equation} \label{Eq:OptExt}
		\int_D |f|^2e^{-\varphi} dV \leq \Vol(D)e^{-\varphi(0)}.
	\end{equation}
	Using an iteration method, the same conclusion also holds if we replace $|f|^2$ by $|f|^p$, where $0<p<2$ (see \cite{GZ15}). Following Deng--Ning--Wang's \cite{DNW} work, we introduce the following definition.
	
	\begin{Definition} \label{Def:OptExtProp}
		Let $B\subset\CC^n$ be a bounded balanced domain and $\calB$ the family of all balanced domains with the same shape as $B$. Let $p>0$ be a constant. An upper semi-continuous function $\varphi$ defined on a domain $\Omega\subset\CC^n$ is said to satisfy the \emph{optimal $L^p$ extension property} with respect to $B$ if for every $x\in\Omega$ with $\varphi(x)>-\infty$ and every $D\in\calB$ with $x+D\Subset\Omega$, there exists an $f\in\calO(x+D)$ such that $f(x)=1$ and
		\begin{equation} \label{Eq:OptExtProp}
			\int_{x+D} |f|^p e^{-\varphi} \,dV \leq \Vol(D) e^{-\varphi(x)}.
		\end{equation}
	\end{Definition}
	
	Then Guan--Zhou's \cite{GZ15} optimal $L^p$ extension theorem implies the following result:
	
	\begin{quote} \itshape
		Let $B\subset\CC^n$ be a bounded pseudoconvex balanced domain and $0<p\leq2$ a constant. Then any plurisubharmonic function $\varphi$ defined on a domain $\Omega\subset\CC^n$ satisfies the optimal $L^p$ extension property with respect to $B$.
	\end{quote}
	
	Similarly to \cite{DNW}, we show that plurisubharmonic functions can be characterized by the optimal $L^p$ extension property with respect to a fixed bounded balanced domain $B$, thereby establishing a converse of Guan--Zhou's theorem.
	
	\begin{theorem} \label{Thm:CharPSH}
		Let $\varphi$ be an upper semi-continuous function defined on a domain $\Omega\subset\CC^n$. Let $p>0$ be a constant. If $\varphi$ satisfies the optimal $L^p$ extension property with respect to some bounded balanced domain $B\subset\CC^n$, then $\varphi$ is plurisubharmonic on $\Omega$.
	\end{theorem}
	
	We now turn to the \textit{quantitative} relation between plurisubharmonicity and $L^2$ extension properties. Let $\varphi$ be a plurisubharmonic function defined on a bounded pseudoconvex balanced domain $D\subset\CC^n$, with $\varphi(0)>-\infty$. When $\varphi$ is \textit{pluriharmonic}, the estimate in \eqref{Eq:OptExt} is sharp: for any $f\in\calO(D)$ with $f(0)=1$, one has $\int_D |f|^2e^{-\varphi} dV \geq \Vol(D)e^{-\varphi(0)}$. When $\varphi$ is smooth and \textit{strictly plurisubharmonic}, it is possible to obtain a sharper estimate: there exists some $f\in\calO(D)$ with $f(0)=1$ such that the inequality \eqref{Eq:OptExt} becomes strict (see Hosono \cite{Hos}, Kikuchi \cite{Kik}, Xu--Zhou \cite{XZ}).
	
	Motivated by these observations, Inayama \cite{Ina26a} introduced the concept of \textit{$L^2$ extension index}. Let $\varphi$ be an upper semi-continuous function on $\Omega\subset\CC^n$. For any $x\in\Omega$ with $\varphi(x)>-\infty$, and any holomorphic cylinder $P$ with $x+P\Subset\Omega$, the $L^2$ extension index is defined as
	\begin{equation*}
		L_\varphi(x,P) = \inf\left\{ \frac{\int_{x+P}|f|^2e^{-\varphi}dV}{\Vol(P)e^{-\varphi(x)}} : f\in\calO(x+P),f(x)=1 \right\}.
	\end{equation*} 
	In other words, $L_\varphi(x,P)$ compares the norm of the minimal $L^2$ extension on $x+P$ with the uniform estimate provided by Guan--Zhou's theorem. Now, Guan--Zhou's \cite{GZ15} theorem says that $L_\varphi\leq1$ for plurisubharmonic $\varphi$, Deng--Ning--Wang's \cite{DNW} theorem says that $L_\varphi\leq1$ implies the plurisubharmonicity of $\varphi$, and the sharper estimate means $L_\varphi<1$ for smooth strictly plurisubharmonic $\varphi$. Moreover, Liu--Xu \cite{LX24} proved that a real-valued measurable function $\varphi$ is pluriharmonic if and only if $L_\varphi\equiv1$. We refer the reader to Xu \cite{Xu} for further characterizations of pluriharmonic functions via $L^2$ extension conditions.
	
	Throughout this note, we denote the average of a function $f$ over a domain $D$ by
	\[ \fint_D f\,dV:=\frac{1}{\Vol(D)}\int_D f\,dV. \]
	Following \cite{LX24}, we measure the size of a holomorphic cylinder $P=\mU(\DD_r\times\BB_s^{n-1})$ by
	\begin{equation*}
		\mathfrak{d}(P) := \left( \fint_P|z|^2 dV\right)^{1/2} = \sqrt{\frac{1}{2}r^2+\frac{n-1}{n}s^2}.
	\end{equation*}
	Inayama \cite{Ina26a} and Liu--Xu \cite{LX24} established a quantitative relation between $L_\varphi$ and the positivity of $\sqrt{-1}\pd\bar{\pd}\varphi$: assume that $\varphi$ is smooth; given $x\in\Omega$ and $c\in\RR$, if $L_\varphi(x,P) \leq 1-c\mathfrak{d}(P)^2$ for every sufficiently small holomorphic cylinder $x+P\Subset\Omega$, then $\sqrt{-1}\pd\bar{\pd}\varphi \geq c\omega$ at $x$, where $\omega=\sqrt{-1}\pd\bar{\pd}|z|^2$ is the standard K\"ahler metric on $\CC^n$ (see \cite{Ina26a,LX24} for more precise statements).
	
	In a subsequent paper \cite{Ina26b}, Inayama further studied the asymptotic expansion of $L_\varphi(x,P)$ as $\mathfrak{d}(P)\to0^+$. If $\varphi$ is smooth, then
	\begin{equation*}
		L_\varphi(x,P_{\mU,r,s}) = 1 - \frac{r^2}{2} \frac{\pd^2\varphi}{\pd w_1\pd\bar{w}_1}(x) - \frac{s^2}{n} \sum_{j=2}^n \frac{\pd^2\varphi}{\pd w_j\pd\bar{w}_j}(x) + O((r^2+s^2)^2),
	\end{equation*}
	where $w=\mU z$ is a unitary change of the coordinates of $\CC^n$. Indeed, Inayama's result is stated for Hermitian holomorphic vector bundles. We only recall the trivial line bundle case for simplicity.
	
	The goal of the remaining part is to extend the results of \cite{LX24, Ina26a, Ina26b} to the setting of Definition \ref{Def:SameShape}. For this purpose, we introduce a general definition of \textit{$L^p$ extension index}:
	
	Let $\varphi$ be an upper semi-continuous function on $\Omega\subset\CC^n$. For any constant $p>0$, any $x\in\Omega$ with $\varphi(x)>-\infty$, and any bounded balanced domain $D\subset\CC^n$ with $x+D\Subset\Omega$, we define
	\begin{equation} \label{Eq:LpExtIndex}
		L_\varphi^{(p)}(x,D) = \inf\left\{ \frac{\int_{x+D}|f|^pe^{-\varphi}dV}{\Vol(D)e^{-\varphi(x)}}: f\in\calO(x+D),f(x)=1 \right\}.
	\end{equation}
	
	Using Montel's theorem, the infimum in \eqref{Eq:LpExtIndex} is always attained, whenever $L_\varphi^{(p)}(x,D)<+\infty$. With this notion, Guan--Zhou's \cite{GZ15} optimal $L^p$ extension theorem implies that, if $\varphi$ is plurisubharmonic, $0<p\leq 2$, and $D$ is pseudoconvex, then $L_\varphi^{(p)}(x,D) \leq 1$. We may also reformulate Theorem \ref{Thm:CharPSH} as follows:
	
	\begin{quote} \itshape
		Let $\varphi$ be an upper semi-continuous function on $\Omega\subset\CC^n$, and fix $p>0$. Let $B\subset\CC^n$ be a bounded balanced domain and $\calB$ the family of all balanced domains with the same shape as $B$. If $L_\varphi^{(p)}(x,D) \leq 1$ for any $x\in\Omega$ with $\varphi(x)>-\infty$ and any $D\in\calB$ with $x+D\Subset\Omega$, then $\varphi$ is plurisubharmonic.
	\end{quote}
	
	Our main result is a third-order expansion of the $L^p$ extension index.
	
	\begin{theorem} \label{Thm:Expansion}
		Let $\varphi$ be a smooth real-valued function defined on a bounded balanced domain $D\subset\CC^n$. Let $p>0$ be a constant. Then we have a third-order expansion
		\begin{equation*}
			L_\varphi^{(p)}(0,tD) = 1 - \alpha t^2 + O(t^4)
		\end{equation*}
		as $t\to0^+$, where $\alpha$ is given by
		\begin{equation*}
			\alpha = \sum_{j,k=1}^n \varphi_{z_j\bar{z}_k}(0) \fint_D z_j\bar{z}_k \,dV = \tr_g(\sqrt{-1}\pd\bar{\pd}\varphi) \big|_0,
		\end{equation*}
		and $g=\sqrt{-1}\pd\bar{\pd} \big(\log K_D(z,z)\big)$ is the Bergman metric of $D$.
	\end{theorem}
	
	When $D$ is a holomorphic cylinder, this expansion formula essentially recovers Inayama's \cite{Ina26b} result (in the case of trivial line bundles). However, our approach is different. Moreover, we give a geometric interpretation of the second-order coefficient, showing how the Bergman metric of $D$ and the positivity of $\sqrt{-1}\pd\bar{\pd}\varphi$ affect the $L^p$ extension index.
	
	As an application of Theorem \ref{Thm:Expansion}, we obtain the following quantitative relation between $L_\varphi^{(p)}$ and the positivity of $\sqrt{-1}\pd\bar{\pd}\varphi$.
	
	\begin{theorem} \label{Thm:Quantitative}
		Let $B\subset\CC^n$ be a bounded balanced domain and $\calB$ the family of all balanced domains with the same shape as $B$. Let $\varphi$ be a smooth real-valued function defined on a domain $\Omega\subset\CC^n$. Fix $p>0$ and $x\in\Omega$. Then the following are equivalent:
		\begin{itemize}
			\item[(i)] $\sqrt{-1}\pd\bar{\pd}\varphi \geq c\omega$ at $x$, where $c\in\RR$ and $\omega=\sqrt{-1}\pd\bar{\pd}|z|^2$;
			\item[(ii)] for any $\eps>0$, there exists a constant $\delta>0$ such that for any $D\in\calB$ with $x+D\Subset\Omega$ and $\Diam(D)<\delta$, one has
			\begin{equation*}
				L_\varphi^{(p)}(x,D) \leq 1-(c-\eps)\fint_D|z|^2dV.
			\end{equation*}
		\end{itemize}
	\end{theorem}
	
	When $p=2$ and $B$ is the standard holomorphic cylinder, Theorem \ref{Thm:Quantitative} reduces to the trivial line bundle case of Theorem 1.1 in \cite{LX24}. Indeed, Theorem \ref{Thm:Quantitative} could also be proved by arguments similar to those in \cite{LX24}, but we prefer a proof based on Theorem \ref{Thm:Expansion}.
	
	The results of this note extend readily to the setting of Hermitian holomorphic vector bundles, and Theorem 1.3 and Theorem 1.5 of \cite{LX24} can also be extended to the setting of Definition \ref{Def:SameShape}. Due to length considerations, we do not pursue these extensions in this note.
	
	\section{Mean-value inequalities and the optimal \texorpdfstring{$L^p$}{Lp} extension property}
	
	An upper semi-continuous function $\varphi: \Omega\subset\CC^n \to [-\infty,+\infty)$ is plurisubharmonic if and only if it satisfies the mean-value inequality on every affine disc $x+\xi\DD\Subset\Omega$. Each such disc is a one-dimensional object. In some situations, equi-dimensional conditions are more useful.
	
	In this section, we prove several characterizations of plurisubharmonic functions in terms of a family of balanced domains having the same shape.
	
	\begin{lemma}[{\cite[Theorem 1.6.3]{Hormander}}]\label{lem:hormander}
		Let $\Omega\subset\CC$ be open, and let $u:\Omega\to[-\infty,+\infty)$ be upper semi-continuous. Then $u$ is subharmonic if and only if the following condition holds:
		
		For every $z\in\Omega$ and every $0 < \delta < d(z,\Omega^\complement)$, there exists a positive measure $\mu$ supported in $[0,\delta]$, with $\mu((0,\delta])>0$, such that
		\begin{equation*}
			u(z) \leq \frac{1}{2\pi\mu([0,\delta])} \int_{[0,\delta]} \left( \int_0^{2\pi} u(z+re^{i\theta}) \,d\theta \right) d\mu(r).
		\end{equation*}
	\end{lemma}
	
	\begin{proof}[\normalfont\bfseries Proof of Theorem \ref{Thm:MVIneq}]
		\textit{Necessity.} Suppose that $\varphi$ is plurisubharmonic on $\Omega$. Fix $x\in\Omega$ and $D\in\calB$ with $x+D\Subset\Omega$. We apply the mean-value inequality on each circle $x+w\mathbb{S}^1$. Fubini's theorem and the rotational invariance of $D$ give
		\begin{align*}
			\varphi(x) & \leq \frac{1}{\Vol(D)} \int_D \left( \frac{1}{2\pi} \int_0^{2\pi} \varphi(x+e^{i\theta}w) d\theta \right) \,dV(w) \\
			& = \frac{1}{2\pi} \int_0^{2\pi} \left( \frac{1}{\Vol(D)} \int_D \varphi(x+e^{i\theta}w) \,dV(w) \right) d\theta \\
			& = \frac{1}{2\pi} \int_0^{2\pi} \left( \frac{1}{\Vol(D)} \int_{x+D} \varphi(z) \,dV(z) \right) d\theta = \frac{1}{\Vol(D)} \int_{x+D}\varphi \,dV.
		\end{align*}
		
		\textit{Sufficiency.} If $n=1$, then $B\subset\CC$ is a disc centered at the origin, and the statement follows directly from Lemma \ref{lem:hormander}. Therefore, we assume that $n\geq2$.
		
		Replacing the model domain $B$ by $\lambda B$ ($\lambda>0$) if necessary, we may assume $\sup_{z\in B} |z| < 1$. For $\tau\in\CC$, set
		\begin{equation*}
			B_\tau=\{z''\in\CC^{n-1}:(\tau,z'')\in B\} \quad\text{and}\quad
			q(\tau)=\frac{\Vol_{2n-2}(B_\tau)}{\Vol(B)}.
		\end{equation*}
		Since $B$ is balanced, $q(e^{i\theta}\tau) = q(\tau)$ for any $\theta\in\RR$. Thus there is a nonnegative function $Q$ on $[0,+\infty)$ such that $q(\tau)=Q(|\tau|)$. Clearly, $\supp Q\subset[0,1]$ and
		\begin{equation*}
			2\pi \int_0^\infty \rho Q(\rho) \,d\rho = \int_\CC q(\tau) \,dA(\tau) = 1.
		\end{equation*}
		
		Fix a point $z_0\in\Omega$ and a unit vector $\xi\in\CC^n$. We need to show that $u(\tau)=\varphi(z_0+\tau\xi)$ is subharmonic on the slice $L=\{\tau\in\CC: z_0+\tau\xi\in\Omega\}$. In the following, we fix $\tau_0\in L$ and $0<\delta<d(\tau_0,L^\complement)$. We set $x_0 = z_0+\tau_0\xi \in \Omega$.
		
		Choose a unitary matrix $\mU\in U(n)$ with $\mU\mathrm{e}_1=\xi$, where $\mathrm{e}_1,\ldots,\mathrm{e}_n$ is the standard orthonormal basis of $\CC^n$. For $s>0$, set
		\[ \mA_s=\diag(\delta,s,\cdots,s) \quad\text{and}\quad D_s=\mU\mA_sB. \]
		Since $\tau_0+\delta\DD \Subset L$, we know $x_0+\delta\xi\DD \Subset \Omega$, and then $x_0+D_s \Subset \Omega$ for sufficiently small $s$. For these $s$, the assumed inequality and the change of variables $z=x_0+\mU\mA_s w$ give
		\begin{equation*}
			\varphi(x_0) \leq \frac{1}{\Vol(D_s)} \int_{x_0+D_s} \varphi(z) \,dV(z) = \frac{1}{\Vol(B)} \int_B \varphi (x_0+\mU\mA_s w) dV(w).
		\end{equation*}
		Since $\varphi$ is upper semi-continuous, we know $\varphi$ is bounded from above on any compact subset of $\Omega$. Applying Fatou's lemma and using the upper semicontinuity of $\varphi$, we obtain
		\begin{align*}
			\varphi(x_0) & \leq \limsup_{s\to0} \fint_B \varphi\bigg(x_0+\delta w_1\xi + s\sum_{j=2}^n w_j\mU\mathrm{e}_j\bigg) \,dV(w) \\
			& \leq \fint_B \limsup_{s\to0} \varphi\bigg(x_0+\delta w_1\xi + s\sum_{j=2}^n w_j\mU\mathrm{e}_j\bigg) \,dV(w) \\
			& \leq \fint_B \varphi(x_0+\delta w_1\xi) \,dV(w).
		\end{align*}
		Then Fubini's theorem gives
		\begin{equation*}
			u(\tau_0) = \varphi(x_0) \leq \int_\CC \varphi(x_0+\delta\tau\xi)q(\tau) \,dA(\tau) = \int_\CC u(\tau_0+\delta\tau)q(\tau) \,dA(\tau).
		\end{equation*}
		Passing to polar coordinates, we find
		\begin{align*}
			u(\tau_0) & \leq \int_0^\infty \left( \int_0^{2\pi} u(\tau_0 + \rho\delta e^{i\theta}) \, d\theta \right) \rho Q(\rho) \, d\rho \\
			& = \int_0^\infty \left( \int_0^{2\pi} u(\tau_0 + re^{i\theta}) \, d\theta \right) \frac{r}{\delta^2} Q\left(\frac{r}{\delta}\right) dr.
		\end{align*}
		We define a positive measure $\mu$ by
		\[ d\mu = \frac{r}{\delta^2} Q\left(\frac{r}{\delta}\right) dr, \]
		which is supported in $[0,\delta]$ and satisfies $\mu((0,\delta])=1/2\pi$. Then the above inequality becomes
		\begin{equation*}
			u(\tau_0) \leq \frac{1}{2\pi\mu([0,\delta])} \int_{[0,\delta]} \left(\int_0^{2\pi} u(\tau_0+re^{i\theta}) d\theta \right) d\mu(r).
		\end{equation*}
		Lemma \ref{lem:hormander} shows that $u(\tau)=\varphi(z_0+\tau\xi)$ is subharmonic. Since $z_0$ and $\xi$ are arbitrary, we conclude that $\varphi$ is plurisubharmonic.
	\end{proof}
	
	\begin{corollary}\label{Cor:Affine}
		Let $\varphi$ be an upper semi-continuous function defined on a domain $\Omega\subset\CC^n$. Then $\varphi$ is plurisubharmonic if and only if $\varphi\circ F$ is subharmonic on $F^{-1}(\Omega)$ for every invertible complex affine map $F:\CC^n\to\CC^n$.
	\end{corollary}
	
	\begin{proof}
		\textit{Necessity}. Since a complex affine map $F:\CC^n\to\CC^n$ is holomorphic, we obtain that $\varphi \circ F$ is plurisubharmonic, and hence subharmonic.
		
		\textit{Sufficiency}. We denote by $\calB$ the family of all balanced domains with the same shape as the unit ball $\BB^n$. Fix $x\in\Omega$ and $D\in\calB$ with $x+D\Subset\Omega$. Write $D=\mU\mA\BB^n$, where $\mU\in U(n)$ and $\mA=\diag(a_1,\ldots,a_n)$ with $a_j>0$. Set $F(z)=x+\mU\mA z$. By assumption, $\varphi\circ F$ is subharmonic on $F^{-1}(\Omega)$, and hence satisfies the mean-value inequality on $\BB^n\subset F^{-1}(\Omega)$, i.e.,
		\[ (\varphi\circ F)(0) \leq \frac{1}{\Vol(\BB^n)} \int_{\BB^n} \varphi\circ F \,dV. \]
		Then a change of variables $w=F(z)$ gives
		\begin{equation*}
			\varphi(x) \leq \frac{1}{\Vol(\BB^n)} \int_{\BB^n} \varphi(x+\mU\mA z) \,dV(z) = \frac{1}{\Vol(D)} \int_{x+D} \varphi(w) \,dV(w).
		\end{equation*}
		Applying Theorem \ref{Thm:MVIneq}, we conclude that $\varphi$ is plurisubharmonic.
	\end{proof}
	
	This classical fact was used in Li--Meng--Ning--Zhou's recent work \cite{LMNZ26} on a converse to the Skoda division theorem. They only considered the case where $\varphi$ is smooth and obtained the conclusion by computing the complex Hessian of $\varphi\circ F$.
	
	In the following, we fix a bounded balanced domain $B\subset\CC^n$ and denote by $\calB$ the family of all balanced domains with the same shape as $B$. We now use Theorem \ref{Thm:MVIneq} to prove Theorem \ref{Thm:CharPSH}.
	
	\begin{proof}[\normalfont\bfseries Proof of Theorem \ref{Thm:CharPSH}]
		Fix $x\in \Omega$ with $\varphi(x)>-\infty$ and $D\in\calB$ with $x+D \Subset \Omega$. By the optimal $L^p$ extension property, there exists $f\in\calO(x+D)$ satisfying $f(x)=1$ and
		\begin{equation*}
			\fint_{x+D} |f|^p e^{-\varphi} \,dV \leq e^{-\varphi(x)}.
		\end{equation*}
		Taking logarithms and applying Jensen's inequality, we obtain
		\begin{equation*}
			p\fint_{x+D}\log|f|\,dV - \fint_{x+D}\varphi\,dV \leq \log\left(\fint_{x+D}|f|^p e^{-\varphi}\,dV\right) \leq -\varphi(x).
		\end{equation*}
		Since $\log|f|$ is plurisubharmonic, the necessity part of Theorem \ref{Thm:MVIneq} gives
		\[ 0 = \log|f(x)| \leq \fint_{x+D} \log|f|\,dV. \]
		Consequently,
		\[ \varphi(x) \leq \fint_{x+D}\varphi\,dV. \]
		This inequality is trivial when $\varphi(x)=-\infty$. The sufficiency part of Theorem \ref{Thm:MVIneq} implies that $\varphi$ is plurisubharmonic on $\Omega$.
	\end{proof}
	
	Let $\varphi$ be an upper semi-continuous function on $\Omega\subset\CC^n$. If $\varphi$ is not plurisubharmonic, Theorem \ref{Thm:MVIneq} guarantees a subdomain $x+D\Subset\Omega$ with $D\in\calB$ on which the mean-value inequality fails. When $\varphi$ is smooth, we can find such an $x+D$ explicitly.
	
	The following property of balanced domains plays an important role in our proof.
	
	\begin{lemma} \label{Lemma:rotation}
		Let $D$ be a bounded balanced domain in $\CC^n$. For any multi-indices $\mu$ and $\nu$ with $|\mu|\neq|\nu|$, we have
		\[ \int_D z^\mu\bar{z}^\nu\,dV(z) = 0. \]
	\end{lemma}
	
	\begin{proof}
		We choose $\theta\in\RR$ such that $e^{i\theta(|\mu|-|\nu|)}\neq1$. Since $e^{i\theta}D=D$, the change of variables $z=e^{i\theta}w$ gives
		\begin{align*}
			\int_D z^\mu\bar{z}^\nu\,dV(z) = \int_D(e^{i\theta}w)^\mu(e^{-i\theta}\bar{w})^\nu\,dV(w) = e^{i\theta(|\mu|-|\nu|)} \int_D w^\mu\bar{w}^\nu\,dV(w).
		\end{align*}
		This completes the proof.
	\end{proof}
	
	\begin{lemma}\label{lem:balanced-negative-mean}
		Let $\varphi$ be a real-valued $C^2$ function on a domain $\Omega\subset\CC^n$. If $\varphi$ is not plurisubharmonic at $x\in\Omega$, then there exists $D\in\calB$ with $x+D\Subset\Omega$ such that
		\[ \varphi(x)>\fint_{x+\eps D}\varphi\,dV\qquad\text{for every }\eps\in(0,1]. \]
	\end{lemma}
	
	\begin{proof}
		Without loss of generality, we may assume that $x=0$. Choose a unitary matrix $\mT\in U(n)$ that diagonalizes the complex Hessian of $\varphi$ at the origin. Taylor's formula then gives
		\begin{equation*}
			\varphi(\mT^{-1}\zeta) = \varphi(0) + \operatorname{Re} \left(\sum_{j=1}^n\alpha_j\zeta_j + \sum_{j,k=1}^n\beta_{jk}\zeta_j\zeta_k\right) + \sum_{j=1}^n\lambda_j|\zeta_j|^2 + o(|\zeta|^2),
		\end{equation*}
		where $\alpha_j,\beta_{jk}\in\CC$ and $\lambda_j\in\RR$. Since $\varphi$ is not plurisubharmonic at $0$, we have $\lambda_1<0$. Set $\delta=|\lambda_1|/2$. There exists a neighborhood $V\Subset\mT\Omega$ of the origin such that $o(|\zeta|^2)\leq\delta|\zeta|^2$ on $V$.
		
		Fix $a_1>0$. Since $\lambda_1+\delta<0$, we can choose $a_2,\ldots,a_n>0$ small enough so that
		\begin{equation}\label{251}
			\sum_{j=1}^n(\lambda_j+\delta)a_j^2\int_B|w_j|^2\,dV(w)<0.   
		\end{equation}
		Set $\mA=\diag(a_1,\ldots,a_n)$, rescaling it by a positive constant if necessary so that $\mA B\Subset V$. Let $\mU=\mT^{-1}$ and define $D=\mU\mA B$. Clearly, $D\in\calB$ and $D\Subset\Omega$.
		
		For every $\eps\in(0,1]$, the change of variables $z=\mT^{-1}\zeta$, together with Lemma \ref{Lemma:rotation}, yields
		\begin{align*}
			\int_{\eps D}\varphi(z)\,dV(z) & = \int_{\eps \mA B}\varphi(\mT^{-1}\zeta)\,dV(\zeta)\\
			& = \Vol(\eps \mA B)\varphi(0) + \int_{\eps \mA B}\bigg(\sum_{j=1}^n\lambda_j|\zeta_j|^2+o(|\zeta|^2)\bigg)\,dV(\zeta)\\
			& \leq \Vol(\eps \mA B)\varphi(0) + \sum_{j=1}^n(\lambda_j+\delta) \int_{\eps \mA B}|\zeta_j|^2\,dV(\zeta).
		\end{align*}
		Here, we used the estimate $o(|\zeta|^2)\leq\delta|\zeta|^2$ on $\eps\mA B\subset V$. Setting $\zeta=\eps\mA w$, we obtain
		\begin{equation*}
			\frac{1}{\Vol(\eps \mA B)} \int_{\eps \mA B}|\zeta_j|^2\,dV(\zeta)=\frac{1}{\Vol(B)}\eps^2a_j^2\int_B|w_j|^2\,dV(w).
		\end{equation*}
		Therefore,
		\begin{align*}
			\int_{\eps D}\varphi(z)\,dV(z) & \leq \Vol(\eps \mA B) \bigg(\varphi(0) + \frac{\eps^2}{\Vol(B)} \sum_{j=1}^n (\lambda_j+\delta)a_j^2 \int_B|w_j|^2\,dV(w)\bigg) \\
			& < \Vol(\eps \mA B) \varphi(0) = \Vol(\eps D)\varphi(0),
		\end{align*}
		where we used \eqref{251} in the second inequality. This proves the lemma.
	\end{proof}
	
	\begin{corollary}\label{cor:balanced-sequential-mean}
		Let $\varphi$ be a real-valued $C^2$ function on a domain $\Omega\subset\CC^n$. Suppose that for every $x\in\Omega$ and every $D\in\calB$, there is a sequence of positive numbers $\{\eps_j\}$ decreasing to $0$ such that $x+\eps_jD\Subset\Omega$ and
		\begin{equation}\label{eq:balanced-sequential-mean}
			\varphi(x)\leq\fint_{x+\eps_jD}\varphi\,dV.
		\end{equation}
		Then $\varphi$ is plurisubharmonic on $\Omega$.
	\end{corollary}
	
	\begin{proof}
		It follows immediately from Lemma \ref{lem:balanced-negative-mean} by contradiction.
	\end{proof}
	
	In other words, to prove the plurisubharmonicity of a $C^2$ function, we only need to verify the mean-value inequality on sufficiently small testing domains $x+D$. This kind of infinitesimal characterization has been used in \cite{LXZ}.
	
	\section{Asymptotic expansion of the \texorpdfstring{$L^p$}{Lp} extension index} \label{sec:expansion}
	
	In this section, we study the asymptotic expansion of the $L^p$ extension index.
	
	\begin{theorem}\label{thm:expansion}
		Let $\varphi$ be a smooth real-valued function defined on a bounded balanced domain $D\subset\CC^n$. Let $p>0$ be a constant. Then we have a third-order expansion
		\begin{equation*}
			L_\varphi^{(p)}(0,tD) = 1 - \alpha t^2 + O(t^4)
		\end{equation*}
		as $t\to0^+$, where $\alpha$ is given by
		\begin{equation}\label{eq:alpha}
			\alpha = \sum_{j,k=1}^n \varphi_{z_j\bar{z}_k}(0) \fint_D z_j\bar{z}_k \,dV.
		\end{equation}
	\end{theorem}
	
	\begin{proof}
		Taylor's formula at the origin gives
		\begin{equation*}
			\varphi(z)=\varphi(0)+2\operatorname{Re}h(z)+\sum_{j,k=1}^n c_{jk}z_j\bar{z}_k+\sum_{j,k,l=1}^n b_{jkl}z_j z_k \bar{z}_l+\sum_{j,k,l=1}^n\overline{b_{jkl}}\bar{z}_j \bar{z}_k z_l+R_4(z),
		\end{equation*}
		where $c_{jk}=\varphi_{z_j\bar{z}_k}(0)$, $b_{jkl}=\frac{1}{2}\varphi_{z_jz_k\bar{z}_l}(0)$, and
		\begin{equation*}
			h(z)=\sum_{j=1}^n\varphi_{z_j}(0)z_j+\frac{1}{2}\sum_{j,k=1}^n\varphi_{z_j z_k}(0)z_jz_k+\frac{1}{6}\sum_{j,k,l=1}^n \varphi_{z_j z_k z_l}(0)z_jz_k z_l.
		\end{equation*}
		For the remainder term, there exist constants $t_0\in(0,1)$ and $C_0>0$ such that $|R_4(z)|\leq C_0|z|^4$ on $t_0D$. By Lemma \ref{Lemma:rotation}, we have
		\begin{equation}\label{vanish term}
			\fint_{t D}h\,dV=0,\ \qquad \fint_{t D}z_jz_k\bar{z}_l\,dV(z)
			=\fint_{t D}\bar{z}_j\bar{z}_kz_l\,dV(z)=0.
		\end{equation}
		For the mixed quadratic term, the change of variables $z=tw$ gives
		\begin{equation}\label{2nd term}
			\frac{1}{\Vol(tD)} \int_{t D}\sum_{j,k=1}^n c_{jk}z_j\bar{z}_k\,dV(z) = \frac{t^{2n+2}}{t^{2n}\Vol(D)} \sum_{j,k=1}^nc_{jk} \int_D w_j\bar{w}_k\,dV(w) =: \alpha t^2,
		\end{equation}
		where 
		\[ \alpha = \frac{1}{\Vol(D)} \sum_{j,k=1}^n c_{jk} \int_D w_j\bar{w}_k\,dV(w). \]
		Moreover, for $t<t_0$, the same change of variables yields
		\begin{equation}\label{remainder term}
			\begin{aligned}
				\left|\frac{1}{\Vol(tD)} \int_{tD}R_4(z)\,dV(z)\right| & \leq \frac{1}{\Vol(t D)} \int_{tD}|R_4(z)|\,dV(z)\\
				& \leq \frac{C_0t^{2n+4}}{t^{2n}\Vol(D)} \int_D|w|^4\,dV(w) =: C_1t^4.
			\end{aligned}
		\end{equation}
		Combining \eqref{vanish term}, \eqref{2nd term} and \eqref{remainder term}, we obtain
		\begin{equation}\label{eq:average-expansion}
			\fint_{t D}\varphi\,dV \leq \varphi(0) + \alpha t^2 + C_1t^4, \quad \forall t<t_0.
		\end{equation}
		
		Let $f\in\calO(t D)$ be a holomorphic function with $f(0)=1$. Since $\log|f|$ is plurisubharmonic, Theorem \ref{Thm:MVIneq} gives
		\[ \fint_{t D} \log|f|\,dV \geq \log|f(0)| = 0. \]
		By Jensen's inequality and \eqref{eq:average-expansion}, for $t<t_0$, we have
		\begin{align*}
			\log\left(e^{\varphi(0)}\fint_{t D}|f|^pe^{-\varphi}\,dV\right)&\geq\varphi(0)+\fint_{t D}p\log|f|\,dV-\fint_{t D}\varphi\,dV\\
			&\geq\varphi(0)-\fint_{t D}\varphi\,dV\geq-\alpha t^2-C_1t^4.
		\end{align*}
		Exponentiating and taking the infimum over $f$, we obtain
		\begin{equation} \label{eq:lower}
			L_\varphi^{(p)}(0,tD) \geq \exp\left(-\alpha t^2-C_1t^4\right) \geq 1-\alpha t^2-C_1t^4, \quad \forall t<t_0,
		\end{equation}
		where the last inequality follows from $e^{-x}\geq1-x$.
		
		On the other hand, let $f:=e^{2h/p}$. Then $f$ is holomorphic on $\CC^n$ and $f(0)=1$. By the definition in \eqref{Eq:LpExtIndex},
		\begin{align*}
			L_\varphi^{(p)}(0,tD) & \leq e^{\varphi(0)} \fint_{tD} \Big|e^{\frac{2h}{p}}\Big|^p e^{-\varphi}\,dV = \fint_{tD} e^{\varphi(0)+2\operatorname{Re}h-\varphi}\,dV \\
			& = \fint_{tD} \exp\bigg(-\sum_{j,k=1}^nc_{jk}z_j\bar{z}_k -\sum_{j,k,l=1}^nb_{jkl}z_jz_k\bar{z}_l -\sum_{j,k,l=1}^n\overline{b_{jkl}}\bar{z}_j\bar{z}_k z_l -R_4(z)\bigg)\,dV \\
			& = \fint_{tD} \bigg(1-\sum_{j,k=1}^nc_{jk}z_j\bar{z}_k -\sum_{j,k,l=1}^nb_{jkl}z_jz_k\bar{z}_l -\sum_{j,k,l=1}^n\overline{b_{jkl}}\bar{z}_j\bar{z}_kz_l +O(|z|^4)\bigg)\,dV,
		\end{align*}
		where the last equality follows from the expansion $e^{-x}=1-x+O(x^2)$ as $x\to0$. Similar to \eqref{remainder term}, there exist constants $t_2\in(0,1)$ and $C_2>0$ such that, for any $t<t_2$, the average of the remainder $O(|z|^4)$ on $tD$ is bounded by $C_2t^4$. Combining this estimate with \eqref{vanish term} and \eqref{2nd term}, we get
		\begin{equation*}
			L_\varphi^{(p)}(0,tD)\leq1-\alpha t^2+C_2t^4, \quad \forall t<t_2.
		\end{equation*}
		Together with \eqref{eq:lower}, this proves the theorem.
	\end{proof}
	
	\begin{remark}\label{3.2}
		The proof of Theorem \ref{thm:expansion} requires only that $\varphi$ be of class $C^4$ near the origin. If $\varphi$ is only of class $C^2$ near the origin, the same argument gives $L_\varphi^{(p)}(0,tD)=1-\alpha t^2+o(t^2)$.
		
		If $\varphi$ is $C^4$ on a neighborhood of $\overline{D}$, a more careful calculation shows that there exists a constant $C=C(n,R,M)$ depending only on
		\begin{equation*}
			n, \quad R=\sup_{z\in D}|z|, \quad M=\max_{|\mu|+|\nu|\leq4}\sup_{z\in D}|\pd^\mu\bar{\pd}^\nu\varphi(z)|,
		\end{equation*}
		such that the remainder in Theorem \ref{thm:expansion} satisfies
		\[ |O(t^4)|\leq Ct^4,\qquad 0<t\leq1. \]
	\end{remark}
	
	To explain the geometric meaning of the second-order coefficient $\alpha$, we first recall the definition of the Bergman metric. For a bounded domain $D\subset\CC^n$, let $A^2(D)=L^2(D)\cap\calO(D)$ denote its Bergman space. Let $\{e_j\}_{j=0}^\infty$ be a complete orthonormal basis of $A^2(D)$. Then the Bergman kernel $K_D(z,w)$ is given by
	\[ K_D(z,w)=\sum_{j=0}^\infty e_j(z)\overline{e_j(w)}, \quad z,w\in D. \]
	Then the Bergman metric of $D$ is defined by
	\begin{equation*}
		g = \sqrt{-1}\sum_{j,k=1}^n g_{jk} dz_j\wedge d\bar{z}_k = \sqrt{-1}\pd\bar{\pd} \big(\log K_D(z,z)\big).
	\end{equation*}
	
	\begin{proposition}\label{prop:bergman}
		Let $D\subset\CC^n$ be a bounded balanced domain, and set
		\begin{equation*}
			\mM=(\mM_{jk})_{1\leq j,k\leq n},\qquad \mM_{jk}=\fint_D z_j\bar{z}_k\,dV(z).
		\end{equation*}
		If we identify the Bergman metric $g$ of $D$ with its coefficient matrix $(g_{jk})$, then
		\begin{equation*}
			g(0)=(\mM^{-1})^{\mathsf T},
		\end{equation*}
		where $^{\mathsf T}$ denotes the transpose.
	\end{proposition}
	
	\begin{proof}
		By Lemma \ref{Lemma:rotation}, homogeneous polynomials of different degrees are orthogonal in $A^2(D)$. We orthonormalize the monomials in increasing order of degree to obtain a complete orthonormal
		basis $\{e_j\}_{j=0}^{\infty}$ of $A^2(D)$. Normalizing the constant function $1$ gives $e_0 =1/\sqrt{\operatorname{Vol}(D)}$. To orthonormalize $\{z_1,\ldots,z_n\}$, we choose $\mT\in\operatorname{GL}(n,\CC)$ such that
		\[ \int_D(\mT z)(\mT z)^*\,dV(z) = \Vol(D)\mT\mM\mT^* = I_n, \]
		where $z=(z_1,\ldots,z_n)^{\mathsf T}$ is regarded as a column vector and ${}^*$ denotes conjugate transpose. Since $\mM$ is a positive definite Hermitian matrix, the choice of $\mT$ is always possible. It follows that
		\[ \mT^*\mT = \frac{1}{\Vol(D)}\mM^{-1}, \]
		and the components of
		\[ \mT z=\bigl(e_1(z),\ldots,e_n(z)\bigr)^{\mathsf T} \]
		form an orthonormal basis of the linear homogeneous polynomials. The remaining basis elements $e_j$ ($j\geq n+1$) are homogeneous polynomials of degree at least two. Therefore,
		\begin{align*}
			K_D(z,z)&=|e_0(z)|^2+\sum_{j=1}^n|e_j(z)|^2+\sum_{j=n+1}^{\infty}|e_j(z)|^2\\
			&=\frac{1}{\Vol(D)}+z^*\mT^*\mT z+O(|z|^4)\\
			&=\frac{1}{\Vol(D)}\left(1+z^*\mM^{-1}z\right)+O(|z|^4).
		\end{align*}
		Since $z^*\mM^{-1}z=O(|z|^2)$, the expansion $\log(1+x)=x+O(x^2)$ gives
		\[ \log K_D(z,z)=-\log\Vol(D)+z^*\mM^{-1}z+O(|z|^4). \]
		Taking second derivatives at the origin eliminates the constant term and the remainder. Hence, 
		\begin{equation*}
			g_{jk}(0)=\left.\frac{\pd^2}{\pd z_j\pd\bar{z}_k}\big(\log K_D(z,z)\big)\right|_{z=0}=\left.\frac{\pd^2}{\pd z_j\pd\bar z_k}\bigl(z^*\mM^{-1}z\bigr)\right|_{z=0}=(\mM^{-1})_{kj},
		\end{equation*}
		that is $g(0)=(\mM^{-1})^{\mathsf T}$.
	\end{proof}
	
	\begin{corollary}\label{cor3.4}
		The second-order coefficient $\alpha$ in Theorem \ref{thm:expansion} equals $\tr_g(\sqrt{-1}\pd\bar{\pd}\varphi) \big|_0$, where $g=\sqrt{-1}\pd\bar{\pd} \big(\log K_D(z,z)\big)$ is the Bergman metric of $D$.
	\end{corollary}
	
	\begin{proof}
		Following the notation of Proposition \ref{prop:bergman},
		\begin{align*}
			\alpha & = \sum_{j,k=1}^n \varphi_{z_j\bar{z}_k}(0) \fint_D z_j\bar {z}_k\,dV(z) = \sum_{j,k=1}^n\varphi_{z_j\bar{z}_k}(0)\mM_{jk} \\
			& = \sum_{j,k=1}^n\varphi_{z_j\bar{z}_k}(0)\left(g(0)^{-1}\right)_{kj} = \tr_g(\sqrt{-1}\pd\bar{\pd}\varphi)\big|_0.
		\end{align*}
		This completes the proof.
	\end{proof}
	
	\section{A quantitative characterization of plurisubharmonicity}
	
	In this section, we prove Theorem \ref{Thm:Quantitative} by using Theorem \ref{Thm:Expansion}. We need the following lemma.
	
	\begin{lemma} \label{lem3.3}
		Let $B$ be a bounded balanced domain in $\CC^n$ and $\calB$ the family of all balanced domains with the same shape as $B$. Then there exists a uniform constant $\kappa$ such that
		\begin{equation*}
			\frac{1}{\kappa}\Diam(D)^2 \leq \fint_D|z|^2dV \leq \kappa\cdot\Diam(D)^2, \quad \forall D\in\calB.
		\end{equation*}
	\end{lemma}
	
	\begin{proof}
		Given $D\in\calB$, we write $D=\mU\mA B$, where $\mU\in U(n)$ and $\mA=\diag(a_1,\ldots,a_n)$ with $a_j>0$. Since $D$ is balanced, we have
		\begin{equation*}
			|z_j|^2\leq|z|^2\leq\frac{1}{4}\Diam(D)^2,\qquad z\in D.
		\end{equation*}
		Averaging over $D$ gives
		\begin{equation}\label{411}
			\fint_D|z|^2\,dV(z)\leq \frac14\Diam(D)^2.
		\end{equation}
		Applying the same estimate to $B$, we obtain
		\[ 0 < m := \min_{1\leq j\leq n} \fint_B|w_j|^2\,dV(w) \leq \frac{1}{4} \Diam(B)^2. \]
		On the other hand, the change of variables $z=\mU\mA w$ gives
		\begin{equation*}
			\fint_D|z|^2\,dV(z) = \fint_B|\mA w|^2\,dV(w) = \sum_{j=1}^n a_j^2 \fint_B|w_j|^2\,dV(w).
		\end{equation*}
		Since $\max_{1\leq j\leq n}a_j\cdot\Diam(B)\geq\Diam(D)$, the above identity yields
		\begin{equation}\label{412}
			\fint_D|z|^2\,dV(z)\geq m\max_{1\leq j\leq n}a_j^2\geq \frac{m}{\Diam(B)^2}\Diam(D)^2.
		\end{equation}
		Set $\kappa=\Diam(B)^2/m\geq4$. By \eqref{411} and \eqref{412}, we have 
		\begin{equation*}
			\frac{1}{\kappa}\Diam(D)^2\leq \fint_D|z|^2\,dV(z)\leq \frac14\Diam(D)^2\leq \kappa\Diam(D)^2.
		\end{equation*}
		This proves the lemma.
	\end{proof}
	
	\begin{proof}[\normalfont\bfseries Proof of Theorem \ref{Thm:Quantitative}]
		\textbf{(i) $\Rightarrow$ (ii):} Choose $R>0$ such that $\BB^n(x,R)\Subset\Omega$. After the translation $z\mapsto z-x$, Remark \ref{3.2} gives a uniform constant $C$ such that
		\begin{equation} \label{Eq:EstLpInd}
			\bigg| L_\varphi^{(p)}(x,tD) - 1 + \bigg(\sum_{j,k}\varphi_{z_j\bar{z}_k}(x) \fint_D z_j\bar{z}_k dV\bigg) t^2 \bigg| \leq Ct^4
		\end{equation}
		for any balanced domain $D$ with $x+D\subset\BB^n(x,R)$ and any $0<t\leq1$. It is important that $C$ is independent of $D$ and $t$.
		
		By Lemma~\ref{lem3.3}, there exists a constant $\kappa>0$ such that
		\begin{equation}\label{3.7}
			\frac{1}{\kappa}\Diam(D)^2\leq\fint_D |z|^2\,dV(z), \quad \forall D\in\calB.
		\end{equation}
		We fix $D\in\calB$ with
		\[ \Diam(D) < \delta := \min\left\{R, \sqrt{\frac{\eps R^4}{\kappa C}} \right\}. \]
		Set the scaling factor $\lambda := \dfrac{R}{\Diam(D)} \geq 1$ and define $D_0=\lambda D$. Then $\Diam(D_0)=R$ and hence $x+D_0 \subset \BB^n(x,R)$. By \eqref{Eq:EstLpInd} and the assumption that $\sqrt{-1}\pd\bar{\pd}\varphi \geq c\omega$ at $x$, for any $0<t\leq1$, we obtain
		\begin{align*}
			L_\varphi^{(p)}(x,t D_0) & \leq 1 - \bigg(\sum_{j,k}\varphi_{z_j\bar{z}_k}(x) \fint_{D_0} z_j\bar{z}_kdV\bigg) t^2 + Ct^4 \\
			& \leq 1 - \bigg(\sum_{j,k} c\delta_{jk}\fint_{D_0} z_j\bar{z}_kdV\bigg) t^2 + Ct^4
			= 1 - ct^2\fint_{D_0} |z|^2 dV + Ct^4.
		\end{align*}
		Taking $t=1/\lambda=\dfrac{\Diam(D)}{R}$, we have $tD_0=D$ and
		\begin{equation*}
			L_\varphi^{(p)}(x,D) \leq 1 - c\fint_D|z|^2 dV + \frac{C\Diam(D)^4}{R^4}.
		\end{equation*}
		The choice of $\delta$ and \eqref{3.7} give
		\begin{equation*}
			\frac{C\Diam(D)^4}{R^4}\leq\frac{\eps}{\kappa} \Diam(D)^2\leq\eps\fint_D |z|^2 dV.
		\end{equation*}
		It follows that
		\begin{equation*}
			L_\varphi^{(p)}(x,D) \leq 1 - (c-\eps)\fint_D|z|^2 dV.
		\end{equation*}
		
		\textbf{(ii) $\Rightarrow$ (i):} Fix $\eps>0$ and let $\delta>0$ be given by $\mathrm{(ii)}$. Clearly, it is sufficient to show that the Hermitian matrix
		$$ \Theta_{jk}^\eps := \varphi_{z_j\bar{z}_k}(x) - (c-\eps)\delta_{jk} $$
		is positive semi-definite for every $\eps>0$. 
		
		Fix $D\in\calB$ and choose $\lambda>0$ small enough so that $x+\lambda D\subset\Omega$. By Theorem \ref{thm:expansion}, there is a constant $C>0$ such that
		\begin{equation}\label{Lower}
			L_\varphi^{(p)}(x,t\lambda D) \geq 1 - \left(\sum_{j,k} \varphi_{z_j\bar{z}_k}(x) \fint_{\lambda D} z_j\bar{z}_k\,dV\right) t^2 - Ct^4, \quad \forall 0<t\ll 1.
		\end{equation}
		By the assumption of $\mathrm{(ii)}$, for $t<\delta/\Diam(\lambda D)$, we have $\Diam(t\lambda D)<\delta$, and then
		\begin{equation}\label{Upper}
			L_\varphi^{(p)}(x,t\lambda D) \leq 1 - (c-\eps)\fint_{t\lambda D}|z|^2dV = 1 -\left((c-\eps)\fint_{\lambda D}|z|^2dV\right)t^2.
		\end{equation}
		Combining \eqref{Lower} and \eqref{Upper}, for all $0<t\ll1$, we have
		\begin{equation*}
			(c-\eps)\fint_{\lambda D}|z|^2dV \leq \sum_{j,k} \varphi_{z_j\bar{z}_k}(x) \fint_{\lambda D} z_j\bar{z}_k\,dV + Ct^2.
		\end{equation*}
		Letting $t\to0^+$, we get
		\begin{equation*}
			(c-\eps)\fint_{\lambda D}|z|^2dV \leq \sum_{j,k} \varphi_{z_j\bar{z}_k}(x) \fint_{\lambda D} z_j\bar{z}_k\,dV.
		\end{equation*}
		Equivalently,
		\begin{equation}\label{Eq:ThetaPos}
			\sum_{j,k}  \Theta_{jk}^\eps\fint_D z_j\bar{z}_k\,dV \geq 0.
		\end{equation}
		
		Write $D=\mU\mA B$, where $\mU\in U(n)$ and $\mA=\diag(a_1,\cdots,a_n)$ with $a_j>0$. Define
		\begin{equation*}
			\mM_{jk} := \fint_D z_j\bar{z}_k \,dV \quad\text{and}\quad\widetilde{\mM}_{jk} := \fint_B z_j\bar{z}_k \,dV. 
		\end{equation*}
		The change of variables $z=\mU\mA w$ yields
		\[ \mM_{jk} = \fint_B (\mU\mA w)_j\overline{(\mU\mA w)_k} dV(w) = \sum_{p,q} (\mU\mA)_{jp}\widetilde{\mM}_{pq}\overline{(\mU\mA)_{kq}}, \]
		that is $\mM = \mU\mA\widetilde{\mM}\mA\mU^*$. Therefore, \eqref{Eq:ThetaPos} becomes
		\begin{equation*}
			\sum_{j,k} \Theta_{jk}^\eps (\mU\mA\widetilde{\mM}\mA\mU^*)_{jk} \geq 0.
		\end{equation*}
		This inequality holds for every unitary $\mU\in U(n)$ and every diagonal $\mA=\diag(a_1,\ldots,a_n)$ with $a_j>0$. By continuity, it remains valid with $a_j\geq0$.
		
		In particular, taking $\mA=\diag(1,0,\dots,0)$, we obtain
		\begin{equation*}
			\widetilde{\mM}_{11}\sum_{j,k=1}^n\Theta_{jk}^\eps\mU_{j1}\overline{\mU_{k1}} \geq 0.
		\end{equation*} 
		Since $\widetilde{\mM}_{11} > 0$ and $\mU\in U(n)$ is arbitrary, it follows that
		\begin{equation*}
			\sum_{j,k=1}^n\Theta^{\eps}_{jk}v_j\bar v_k \geq 0
		\end{equation*}
		holds for any $v\in\CC^n$ with $|v|=1$. Therefore, $\Theta^\eps$ is positive semi-definite as desired.
	\end{proof}

\end{document}